\documentclass[11pt]{amsart}
\usepackage{amsmath,amssymb,amsthm,mathtools}
\usepackage[margin=1.15in]{geometry}
\usepackage{booktabs,array,longtable}
\usepackage[colorlinks=true,linkcolor=cyan,citecolor=cyan,urlcolor=cyan]{hyperref}

\newtheorem{theorem}{Theorem}[section]
\newtheorem{proposition}[theorem]{Proposition}
\newtheorem{lemma}[theorem]{Lemma}

\theoremstyle{definition}
\newtheorem{definition}[theorem]{Definition}

\newcommand{\C}{\mathbf{C}}
\newcommand{\Gm}{\mathbf{G}_m}
\newcommand{\g}{\mathfrak{g}}
\newcommand{\p}{\mathfrak{p}}
\newcommand{\kk}{\mathfrak{k}}
\newcommand{\N}{\mathcal{N}}

\newcommand{\rk}{\operatorname{rk}}
\newcommand{\Spin}{\mathrm{Spin}}
\newcommand{\SL}{\mathrm{SL}}
\newcommand{\GL}{\mathrm{GL}}
\newcommand{\Sp}{\mathrm{Sp}}
\newcommand{\SO}{\mathrm{SO}}
\newcommand{\PGL}{\mathrm{PGL}}

\providecommand{\tr}{\operatorname{tr}}

\title{Classification of spherical nilcones}
\author{Eric Yen-Yo Chen}
\address{Eric Yen-Yo Chen \newline École Polytechnique Fédérale de Lausanne, Lausanne, Switzerland}
\email{eric.chen@epfl.ch}

\begin{document}

\begin{abstract}
Let $G'$ be a semisimple group over $\C$, $V$ an irreducible representation of $G'$, and $G=G'\cdot\Gm$, with $\Gm$ acting on $V$ by scalars. Motivated by automorphic period computations in relative Langlands duality, we determine when the nilcone $\N(V)$ is a spherical $G$-variety.
\end{abstract}

\maketitle
\setcounter{tocdepth}{1}
\tableofcontents

\section{Introduction}

Let $G$ be a connected reductive group over $\C$ and $V$ a finite-dimensional representation. A nonzero polynomial $f\in\C[V]$ is a \emph{$G$-eigenfunction} (or \textit{semi-invariant}) if there exists a character $\chi: G \to \Gm$ so that $g\cdot f=\chi(g)f$ for all $g \in G$. The $G$-eigenfunctions span $\C[V]^{G'}$, where $G'=[G,G]$ is the derived subgroup of $G$. We call
\[
  \N(V)=\{v\in V:\ f(v)=0 \text{ for every homogeneous nonconstant eigenfunction } f\}
\]
the \emph{nilcone} of $V$, which may be equivalently presented as the 0-fiber of the GIT quotient map $V \to V/\!\!/G' = \mathrm{Spec} \, \C[V]^{G'}$. When $V$ is the adjoint representation of $G'$, we recover the usual notion of the nilpotent cone of $G'$.

Two examples of nilcones have played a central role in recent work on relative Langlands duality \cite{BZSV,CV24}: the nilcone of $\mathfrak{sl}_3$ for $\PGL_3\times\Gm$, and the quartic hypersurface in $\C^2\otimes\C^2\otimes\C^2$ invariant under $\mathrm{SL}_2^{\times 3}\times\Gm$. In both cases the nilcone is singular but still \emph{spherical}, provided we define sphericity as having an open Borel orbit and disregard smoothness requirements. As we shall explain in more detail in \S \ref{subsect:motivation}, spherical nilcones underly automorphic integral representations of $L$-functions that appear to be Langlands dualizable, in the sense of \cite{CV24}.

This raises the following natural question:
\begin{center}
\emph{Which (irreducible) representations have $G$-spherical nilcones?}
\end{center}
Note that every spherical representation qualifies, since closed $G$-stable subvarieties of spherical varieties are spherical (in our sense). As spherical irreducible representations were already classified by V. Kac \cite{Kac80}, our main interest thus lies in classifying those representations with spherical nilcones that are not themselves spherical.

\subsection{Main result}
Let $G'$ be a simple algebraic group, $V$ an irreducible $G'$-representation and $G=G'\cdot\Gm$, with $\Gm$ acting on $V$ by scalars. By \textit{spherical}, we mean that a Borel subgroup $B\subset G$ has an open orbit on every irreducible component of $\N(V)$.\footnote{In all cases of spherical $\N(V)$, the nilcone turns out to be irreducible.}

\begin{theorem}\label{thm:main}
$\N(V)$ is $G$-spherical if and only if either $V$ is multiplicity-free for $G$, in which case $(G',V)$ appears in Kac's list (Table \ref{tab:kac}), or $(G',V)$ is isomorphic to one of the ten representations in Table \ref{tab:main} up to isogeny.
\end{theorem}

\begin{table}[h]
\centering
\renewcommand{\arraystretch}{1.15}
\begin{tabular}{llccc}
\toprule
$G'$ & $V$ & $\dim V$ & invariant degrees & $\dim\N(V)$ \\
\midrule
$\SL_2$ & $S^3\C^2$ & $4$ & $4$ & $3$ \\
$\SL_2$ & $S^4\C^2$ & $5$ & $2,3$ & $3$ \\
$\SL_3$ & $\mathfrak{sl}_3$ & $8$ & $2,3$ & $6$ \\
$\Sp_6$ & $\wedge^2_0\C^6$ & $14$ & $2,3$ & $12$ \\
$\Sp_6$ & $\wedge^3_0\C^6$ & $14$ & $4$ & $13$ \\
$\SL_6$ & $\wedge^3\C^6$ & $20$ & $4$ & $19$ \\
$\Spin_{11}$ & $\C^{32}$ (spin) & $32$ & $4$ & $31$ \\
$\Spin_{12}$ & $\C^{32}$ (half-spin) & $32$ & $4$ & $31$ \\
$F_4$ & $\C^{26}$ & $26$ & $2,3$ & $24$ \\
$E_7$ & $\C^{56}$ & $56$ & $4$ & $55$ \\
\bottomrule
\end{tabular}
\vspace{0.2cm}
\caption{The irreducible representations of simple groups that are not multiplicity-free but have spherical nilcone. ``Invariant degrees'' are the degrees of the homogeneous generators of $\C[V]^{G'}$.}\label{tab:main}
\end{table}

\begin{table}[h]
\centering
\renewcommand{\arraystretch}{1.1}
\begin{tabular}{lll}
\toprule
$G'$ & $V$ & invariant degrees \\
\midrule
$\SL_n$, $n\ge2$ & $\C^n$ & none\\
$\SL_n$, $n\ge2$ & $S^2\C^n$ & $n$\\
$\SL_n$, $n\ge4$ & $\wedge^2\C^n$ & $n/2$ ($n$ even), none ($n$ odd)\\
$\Sp_{2n}$, $n\ge2$ & $\C^{2n}$ & none\\
$\SO_n$, $n\ge3$ & $\C^n$ & $2$\\
$\Spin_7$ & $\C^8$ & $2$\\
$\Spin_9$ & $\C^{16}$ & $2$\\
$\Spin_{10}$ & $\C^{16}$ & none\\
$G_2$ & $\C^7$ & $2$\\
$E_6$ & $\C^{27}$ & $3$\\
\bottomrule
\end{tabular}
\vspace{0.2cm}
\caption{Kac's irreducible multiplicity-free representations with $G'$ simple \cite{Kac80}; here $\N(V)=V$ or a hypersurface.}\label{tab:kac}
\end{table}

Suppose now that $G'$ is allowed to be semisimple. It turns out that for the nilcone of an irreducible $G'$-representation to be spherical, $G'$ must have at most three simple factors, and the classification is as follows. 

\begin{theorem}\label{thm:B}
Let $G'$ be semisimple with at least two simple factors, and $V$ an irreducible $G'$-representation on which every simple factor acts nontrivially. Then $\N(V)$ is spherical for $G = G' \cdot \Gm$ if and only if it is isomorphic to one of the following, up to isogeny:
\begin{enumerate}
\item $V$ is multiplicity-free \cite{Kac80}. Then $G'$ has exactly two simple factors and $(G',V)$ is one of:
  \begin{itemize}
  \item $(\SL_n\times\SL_m,\C^n\otimes\C^m)$;
  \item $(\SL_2\times\Sp_{2n}, \C^2 \otimes \C^{2n})$ or $(\SL_3\times\Sp_{2n}, \C^3 \otimes \C^{2n})$, with $n\ge2$;
  \item $(\SL_n\times\Sp_4, \C^n \otimes \C^4)$, with $n\ge4$.
  \end{itemize}
\item $(G',V)=(\SL_2\times\SO_m,\ \C^2\otimes\C^m)$ with $m\ge3$.
\item $(G',V)=(\SL_2\times\Spin_7,\ \C^2\otimes\C^8)$.
\end{enumerate}
\end{theorem}
Taking $m=4$ in Type (2) recovers the triple product $(\mathrm{SL}_2^{\times 3},\C^2\otimes\C^2\otimes\C^2)$, the only example in which $G'$ has more than two simple factors.

\subsection{Structure of the examples}
Apart from $(\Spin_{11}, \C^{32})$, the nine remaining representations of Table \ref{tab:main}, together with the triple product $(\mathrm{SL}_2^{\times 3}, \C^2\otimes\C^2\otimes\C^2)$, can be organized into two conceptual families.

\subsubsection{The Jordan--Kostant--Rallis series}
Let $\mathbf{K}$ be one of $\mathbf{R},\C,\mathbf{H},\mathbf{O}$ (the real, complex, quaternionic or octonionic numbers), and let $J=\mathrm{Herm}_3(\mathbf{K})\otimes_{\mathbf{R}}\C$ be the complexification of the Jordan algebra of $3\times3$ Hermitian matrices over $\mathbf{K}$. Taking $G' = \mathrm{Aut}(J)^\circ$ and $V$ the traceless part of $J$, we have
$$(G',V) = (\mathrm{SO}_3, S^4\C^2), (\mathrm{SL}_3, \mathfrak{sl}_3), (\mathrm{Sp}_6, \wedge^2_0\C^6), \text{ and } (F_4, \C^{26})$$
corresponding to $\mathbf{K}=\mathbf{R},\C,\mathbf{H},\mathbf{O}$, respectively. These are the examples with invariant degrees $2,3$, given by the eigenfunctions $\tr x^2$ and $\det x$.

\subsubsection{The Freudenthal series} 
Let $J$ be a cubic Jordan algebra, and let $G'$ be the corresponding Freudenthal group, acting on $V=\C\oplus J\oplus J\oplus\C$. This construction gives rise to the examples
$$(G',V) = (\mathrm{SL}_2, S^3\C^2), (\mathrm{SL}_2^{\times 3},(\C^2)^{\otimes 3}), (\mathrm{Sp}_6,\wedge^3_0\C^6), (\mathrm{SL}_6,\wedge^3\C^6), (\mathrm{Spin}_{12},\C^{32}), (E_7, \C^{56})$$
corresponding to the Jordan algebras
$$J = \C,\, \C^{\oplus 3}, \, \mathrm{Sym}_3(\C), M_3(\C), \mathrm{Herm}_3(\mathbf{H})\otimes\C,\, \mathrm{Herm}_3(\mathbf{O})\otimes\C, \text{ respectively.}$$
In these examples the nilcone is cut out by a quartic invariant $q$, which can be expressed in terms of the trace form $T$, the cubic norm $N$ and the adjoint $(-)^\sharp$ of $J$:
$$q(\alpha,A,B,\beta) = (\alpha\beta - T(A,B))^2 + 4\alpha N(A) + 4 \beta N(B) - 4 T(A^\sharp,B^\sharp).$$

\subsection{Method}
We write $B,B'$ for Borel subgroups of $G,G'$, respectively. We first establish via Proposition \ref{prop:NC} a necessary numerical condition for $\N(V)$ to be spherical:
\[
  \text{generic $G'$-orbit dimension}\ \le\ \dim\N(V)\ \le\ \dim B=\dim B'+1,
\]
which forces a lower bound on the dimension of the generic stabilizer. By a result of Andreev--Vinberg--\`Elashvili \cite[Corollary]{AVE67}, for simple $G'$ the generic stabilizer is finite exactly when $\dim V>\dim G'$. Together with \`Elashvili's tables of generic stabilizers \cite{Ela72}, this leaves a short list of candidates (Proposition \ref{prop:candidates}), most of which turn out to have spherical nilcone.

To check the candidates, we use a geometric criterion (Lemmas \ref{lem:finite} and \ref{lem:induction}): if $P\subset G$ is a parabolic subgroup and $W$ a representation of $P$ with a generically finite surjection
$$G \times^P W \longrightarrow C,$$
onto an irreducible component $C \subseteq \mathcal{N}(V)$, then $C$ is spherical if and only if $W$ is a spherical representation for a Levi subgroup of $P$. In the Jordan--Kostant--Rallis series we apply this construction to Jacobson--Morozov parabolics associated to \textit{normal $\mathfrak{sl}_2$-triples} in the sense of Kostant--Rallis \cite{KR71}, and to the Siegel-type parabolics of the Freudenthal groups for the Freudenthal series.

\subsection{Motivation: Langlands dual pairs of automorphic periods}
\label{subsect:motivation}
Our primary motivation for classifying spherical nilcones arises from the duality framework for automorphic periods proposed in our joint work with Venkatesh \cite{CV24}. The proposal therein was informed by numerical observations of Ginzburg--Rallis \cite{GR94}, whose two most salient points we summarize here:
\begin{enumerate}
\item Let $(G = G' \times \Gm,V)$ be a linear representation with $\Gm$ acting by scaling, and let $D_V \subset \mathbf{N}$ be the set of invariant degrees of $(G',V)$. Let $\check{G}$ be the Langlands dual group of $G$, on which we consider a cuspidal automorphic form $f \times \chi$. Often, one can find integral representations of the ratio of $L$-functions 
$$\frac{L(f, V,s)}{\prod_{d \in D_V} \, L(\chi^d, ds)}$$
which, when evaluated at $s = 1/2$, gives the nonabelian $L$-function $L_{\mathcal{N}(V)}(f\times \chi)$ of \cite{CV24}. 
\item For establishing Langlands dual pairs of automorphic period formulae, one seeks to compute the automorphic $\N(V)$-period, now of a cuspidal automorphic form $f \times \chi$ on $G$, which takes the shape
$$P_{\N(V)}(f \times \chi) = \int_{G(F) \backslash G(\mathbb{A}_F)} \, (f \times \chi)(g) \sum_{x \in \N(V)(F)} \, \Phi(xg) \, dg$$
where $F$ is a global field, $\mathbb{A}_F$ its ring of adeles, and $\Phi$ is a well-chosen adelic Schwartz function on $\N(V)(\mathbb{A}_F)$. If $\N(V)$ is $G$-spherical, then one expects to establish, on \textit{a priori} representation-theoretic grounds, that the automorphic period $P_{\N(V)}$ can be written as an Euler product. 
\end{enumerate}
With this in mind, we may regard Theorems \ref{thm:main} and \ref{thm:B} as a proposal: each entry should give rise to a Langlands dual pair of automorphic period formulae in the sense of \cite{CV24}. We review the status of this proposal to the best of our knowledge in Appendix \ref{appendix}.

\subsection{Notations and conventions}

\begin{itemize}
    \item Throughout, we will let $G'$ be a semisimple group (in fact simple until \S \ref{sec:semisimple}), and $G$ will be a reductive group combining the action of $G'$ on some irreducible representation and a scaling $\Gm$.
    \item If $H$ is a reductive group, we will denote by $B_H$ some Borel subgroup of $H$, and $T_H$ a maximal torus. 
    \item If a certain upper case roman letter has been used to denote an algebraic group, we will denote by its lower case fraktur analogue its Lie algebra, e.g., $\mathfrak{g} = \mathrm{Lie}(G)$.
    \item If $H$ is a reductive group, we will denote by $\Phi^+_H$ its set of positive roots (with respect to an implicitly chosen Borel).
    \item By the rank of a reductive group $H$, denoted $\rk H$, we will always mean the semisimple rank.
\end{itemize}

\subsection{AI usage} We declare our usage of the version of Claude available to us (Opus 5.5) for the following tasks, in order of decreasing significance in our opinion:
\begin{enumerate}
    \item Multiple proofreading rounds once a first draft was completed ``by hand", during which Claude caught loose cases in our original arguments (especially in \S \ref{sec:semisimple}, in Case $(\gamma)$). All drafts and corrections were written by the author. 
    \item Although not necessary for the arguments, Claude recognized that the Type (2) case of Theorem \ref{thm:B} can be regarded as an extension of the Freudenthal series studied in \S \ref{sec:freudenthal}. This observation is recorded in an extended footnote at the beginning of \S \ref{sec:semisimple}. 
    \item Translating the results of Èlashvili \cite{Ela72b} (from Russian to English) and translating the notation of \cite{Djo88} into Bourbaki conventions (used in the case of $F_4$ in Lemma \ref{lem:A2levi} and recorded in a footnote there).  
    \item Provided with the entries, Claude generated the latex code for all tables and arrays. 
\end{enumerate}
Our usage (or lack thereof) of LLMs does not represent a value judgment on our part, but rather an attempt at transparency as we, the junior researchers, navigate the shifting landscape of mathematics. We believe that only by encouraging transparency in our methods will modernized and realistic value systems emerge, taking into account the dignity of researchers and scientific progress.

\subsection{Acknowledgments}  The classification results presented here are the outcome of elementary calculations and acting as a librarian of sorts, whose value we greatly doubted initially in view of recent developments. For this reason, we would like to thank P. Descombes, A. Kaushik, and E. Maneval for their encouragement and reminder that a piece of human understanding, no matter how insignificant it may seem, is perhaps still worth recording and sharing.

\section{Geometric preliminaries}

\subsection{Spherical varieties}
In this note, we will say that a $G$-variety $X$ is \emph{spherical} if a Borel subgroup $B$ has an open orbit on every irreducible component; we require neither normality nor irreducibility. Recall that a representation $V$ of $G$ is spherical if and only if $\C[V]$ is a multiplicity-free $G$-representation \cite{VK78}; we shall use these two terms interchangeably.

First we recall two standard statements for spherical varieties which are used throughout. The reader may consult canonical references such as \cite{Bri86, Vin86} if necessary.
\begin{lemma}\label{lem:closed}
Let $X$ be a spherical $G$-variety. Then $B$ has an open orbit on every irreducible $B$-stable closed subvariety of $X$. In particular, every $G$-stable closed subvariety of $X$ is spherical.
\end{lemma}

\begin{lemma}\label{lem:finite}
Let $f:X\to Y$ be a dominant $G$-equivariant morphism of irreducible $G$-varieties with $\dim X=\dim Y$. Then $X$ is spherical if and only if $Y$ is.
\end{lemma}

Next, we show that sphericity is preserved in some sense under parabolic induction and reduction. The statement is most likely well-known, although we include an argument for completeness.
\begin{lemma}\label{lem:induction}
Let $P\supseteq B$ be a parabolic subgroup with Levi factor $L$, and let $W$ be a $P$-variety. Then $G\times^P W$ is spherical if and only if a Borel subgroup of $L$ has an open orbit on $W$.
\end{lemma}
\begin{proof}
Let $w_0$ be the longest element of the Weyl group of $G$. Then the open $B$-orbit in $G/P$ can be written as $\mathcal{O} = Bw_0P/P$. Consider the $G$-equivariant $W$-fiber bundle
$$\pi: G \times^P W \longrightarrow G/P,$$
then $B$-orbits in $G\times^PW$ lying over $\mathcal{O}$ are in bijection with orbits of $\operatorname{Stab}_B(w_0P)=B\cap w_0Pw_0^{-1}$ acting on the $W$-fiber $\{[w_0,x]:x\in W\}$ above $w_0$. Now for an element $b \in \mathrm{Stab}_B(w_0P)$, its action on this $W$-fiber is given by
$$b[w_0,x]=[w_0,(w_0^{-1}bw_0)x],$$
so the $B$-orbits on $G \times^P W$ are the orbits of $w_0^{-1}Bw_0\cap P=B^-\cap P$ on $W$. As $B^-$ intersects trivially with the unipotent radical of $P$, the group $B^-\cap P=B^-\cap L$ is a Borel subgroup $B_L$ of $L$. Therefore, we have a dense $B$-orbit on $G \times^P W$ (which must necessarily lie over $\mathcal{O}$) if and only if $B_L$ acts with a dense orbit on the $W$-fiber over $w_0$.
\end{proof}

In practice, we will be applying the preceding lemma to a Levi subgroup of $G'$ times the scaling $\Gm$, acting on some well-chosen representations. The following lemma lets us conclude the sphericity of this action for certain \textit{reducible} representations obtained by adding a line to a spherical representation.
\begin{lemma}\label{lem:extraline}
Let $M$ be a connected reductive group with Borel subgroup $B_M$, let $W$ be a spherical $M$-representation, and let $\ell$ be a line on which $M$ acts by a character $\theta$. Suppose that for a generic point $w \in W$, the character $\theta$ is nontrivial on the subgroup
$$\mathrm{Stab}_{B_M}^\circ(w) \subset B_M,$$
the identity component of the stabilizer in $B_M$ of $w$. Then $W\oplus\ell$ is a spherical $M$-representation.
\end{lemma}
\begin{proof}
Suppose $w\in W$ generates an open $B_M$-orbit with stabilizer $S$. The $B_M$-orbit of $(w,c) \in W \oplus \ell$, for $c \neq 0$, fibers over $B_Mw$ with fiber $S\cdot c=\theta(S)c$, which is open in $\ell$ because $\theta|_{S^\circ}\neq1$.
\end{proof}

\subsection{Nilcones}

Let us introduce the fundamental object of study in this note. 
\begin{definition}
    Let $G'$ be a semisimple algebraic group, and let $V$ be a $G'$-representation. The \textit{nilcone} of $V$ is the 0-fiber of the GIT quotient map $\pi: V \to V/\!\!/G'$, i.e., 
    $$\N(V) := \pi^{-1}(\pi(0)) \subset V.$$
    We say that $V$ has \textit{spherical nilcone} if $\N(V)$ is a spherical $G = G' \cdot \Gm$-variety. 
\end{definition}

We establish an elementary but fundamental lower bound on the dimension of a generic stabilizer whenever $V$ has $G$-spherical nilcone.

\begin{proposition}\label{prop:NC}
If $\N(V)$ is $G$-spherical, then the generic stabilizer $H \subset G'$ on $V$ satisfies
\[
  \dim H\ \ge\ |\Phi^+_{G}|-1 .
\]
\end{proposition}
\begin{proof}
We first establish a lower bound on the dimension of (each component of) $\mathcal{N}(V)$, without sphericity assumptions. Being a fiber of $\pi$, the nilcone $\mathcal{N}(V)$ has all of its components of dimension at least $\mathrm{dim}\, V - \mathrm{dim} V/\!\!/ G'$. On the other hand, letting $m$ be the maximum among orbit dimensions of $G'$ acting on $V$, we have
$$\mathrm{dim}\,  V/\!\!/ G' \leq \mathrm{trdeg}\, \C(V)^{G'} = \mathrm{dim} \, V -m$$
by Rosenlicht's theorem. Combining the two inequalities we may conclude that $\mathrm{dim} \, \mathcal{N}(V) \geq m$.

Calculating $m$ explicitly,
$$m = \mathrm{dim} \, G' - \mathrm{dim} \, H = 2|\Phi^+_{G}|+\mathrm{rk} \, G'-\mathrm{dim} \, H.$$ 
On the other hand, assuming sphericity of $\mathcal{N}(V)$ we know that $\mathrm{dim} \, \mathcal{N}(V) \leq \mathrm{dim}\, B = |\Phi^+_{G}| + \mathrm{rk} \, G' +1$, thus
$$2|\Phi^+_{G}| + \mathrm{rk} \, G' - \mathrm{dim} \, H \leq \mathrm{dim}\,  \mathcal{N}(V) \leq |\Phi^+_{G}| + \mathrm{rk} \, G' +1$$
gives the desired inequality.
\end{proof}

\section{Candidates}

The elementary lower bound on generic stabilizers established by Proposition \ref{prop:NC} turns out to be a sharp requirement when we combine it with the classification of Andreev--Vinberg--Èlashvili \cite{AVE67} for irreducible representations whose stabilizers are positive dimensional. It is intuitively clear that if an irreducible representation has positive dimensional generic stabilizers, then it must be ``small" in some sense; this smallness condition turns out \textit{a posteriori} to be equivalent to the convenient condition that the dimension of the representation is bounded above by $\dim G'$, which allows for an effective classification of candidates.\footnote{We are not sure if there is a more elementary way of arriving at this clean condition.} 

\begin{proposition}\label{prop:candidates}
Let $G'$ be simple and $V$ an irreducible $G'$-representation. Assume that the inequality of Proposition \ref{prop:NC} holds. Then $(G',V)$ must be, up to isogeny, isomorphic to one of the following:
\begin{enumerate}
\item a multiplicity-free representation in Kac's Table \ref{tab:kac};
\item (Binary forms). $(\SL_2,S^d\C^2)$ with $d\ge3$;
\item (Jordan--Kostant--Rallis series). $(\SL_3,\mathfrak{sl}_3)$, $(\Sp_6,\wedge^2_0\C^6)$, $(F_4,\C^{26})$;
\item (Freudenthal series). $(\Sp_6,\wedge^3_0\C^6)$, $(\SL_6,\wedge^3\C^6)$, $(\Spin_{12},\C^{32})$, $(E_7,\C^{56})$; 
\item $(\Spin_{11},\C^{32})$.
\end{enumerate}
\end{proposition}
The above classification has no redundancies, but we observe some coincidences between these series: $(\mathrm{SL}_2, S^3\C^2)$ can be regarded as the smallest member of the Freudenthal series, and $(\mathrm{SL}_2, S^4\C^2)\simeq(\SO_3,S^2_0\C^3)$ can be regarded as the smallest member of the Jordan--Kostant--Rallis series. 
\begin{proof}
For $G'=\SL_2$ we have $|\Phi^+_{G}|-1=0$, so the condition of Proposition \ref{prop:NC} is vacuous, and all irreducible representations of $\SL_2$ qualify. This gives (2) together with $S^1,S^2$, which are in Kac's Table \ref{tab:kac}.

Next we consider the case when $\rk G'\ge2$. Then $|\Phi^+_{G}|-1\ge2$, so $\mathrm{dim} \, H > 0$ by Proposition \ref{prop:NC}. We will recall the results of Andreev, Vinberg and \`Elashvili \cite{AVE67} to establish the necessary condition that
$$\mathrm{dim} \, V \leq \mathrm{dim} \, G'$$
and then check the condition of Proposition \ref{prop:NC} case by case. 

For the simple group $G'$ and a representation $V$, one defines the \emph{index} $$l_{G',V}=\operatorname{Tr}_V(X^2)/\operatorname{Tr}((\operatorname{ad}X)^2)$$
which does not depend on $X\in\g'$. The index has a subtle relationship with the generic stabilizer $H \subset G'$, which we review here:
\begin{itemize}
\item \cite[Theorem]{AVE67}: if $l_{G',V}>1$, then a generic point of $V$ has finite stabilizer.
\item \cite[Table]{AVE67} lists the irreducible simple linear groups with $l_{G',V}<1$; all of them have $\dim V<\dim G'$. Moreover $l_{G',V}=1$ holds only for the adjoint representation, for which $\dim V=\dim G'$.
\item \cite[Corollary]{AVE67}: for a simple group, the generic stabilizer is positive dimensional if and only if $\dim V \leq \dim G'$.
\end{itemize}
Hence we are reduced to either adjoint representations or one of the representations in \cite[Table]{AVE67}. Reading off \cite[Table]{AVE67} and adding the adjoint representations, the irreducible representations of simple groups of rank $\ge2$ with $\dim V\le\dim G'$ are the following:
\begin{itemize}
\item the vector representations of classical groups;
\item for $\SL_n$: $\wedge^2\C^n$, $S^2\C^n$, the adjoint representation, and $\wedge^3\C^n$ for $6\le n\le8$;
\item for $\Sp_{2n}$: $\wedge^2_0\C^{2n}$, the adjoint representation, and $(\mathrm{Sp}_6,\wedge^3_0\C^6)$;
\item the spin representations of $\Spin_n$ for $7\le n\le14$, and the adjoint representations of orthogonal groups;
\item For $G_2$: $\C^7,\mathfrak{g}_2$; for $F_4$: $\C^{26},\mathfrak{f}_4$; for $E_6$: $\C^{27},\mathfrak{e}_6$; for $E_7$: $\C^{56},\mathfrak{e}_7$; for $E_8$: $\mathfrak{e}_8$.
\end{itemize}
Their generic stabilizers were calculated in \cite{Ela72}. Comparing with the bound $|\Phi^+|-1$:
\begin{itemize}
\item \emph{Adjoint representations.} Here the generic stabilizer is a Cartan subgroup so $\mathrm{dim} \, H = r$, and $r\ge|\Phi^+|-1$ holds only for $A_1,A_2$.
\item \emph{$(\SL_n,\wedge^3\C^n)$.} The generic stabilizers are $\SL_3\times\SL_3$, $G_2$, $\SL_3$ for $n=6,7,8$. Among these, only $n=6$ qualifies.
\item \emph{$(\Sp_{2n},\wedge^2_0\C^{2n})$.} The generic stabilizer is $\Sp_2^n$ of dimension $3n$, and $3n\ge n^2-1$ only for $n\le3$.
\item \emph{($(\Sp_6,\wedge^3_0\C^6)$.} The generic stabilizer is $\SL_3$, and $8\ge8$.
\item \emph{Spin representations.} The generic stabilizers for $\Spin_n$, $n=7,\dots,14$, are $G_2$, $\Spin_7$, $\Spin_7$, $\Spin_7\ltimes\C^8$, $\SL_5$, $\SL_6$, $\SL_3\times\SL_3$, $G_2\times G_2$ \cite{Igu70,Ela72}. Comparing against $|\Phi^+|-1=8,11,15,19,24,29,35,41$, the cases $n=13,14$ are disqualified while the others qualify. We exclude also the cases $n = 7, 8, 9, 10$ since they are multiplicity free, leaving only $n = 11,12$.
\item \emph{Exceptional groups.} $(G_2,\C^7)$, $(F_4,\C^{26})$, $(E_6,\C^{27})$, $(E_7,\C^{56})$ have generic stabilizers $\SL_3$, $\Spin_8$, $F_4$, $E_6$, which qualify ($8\ge5$, $28\ge23$, $52\ge35$, $78\ge62$). We exclude $(G_2,\C^7)$ and $(E_6,\C^{27})$ since they are multiplicity free, leaving us with $(F_4, \C^{26})$ and $(E_7, \C^{56})$. 
\item \emph{Remaining entries.} Vector representations of classical groups, as well as the symmetric square $(\SL_n,\wedge^2\C^n)$ and exterior square $(\SL_n,S^2\C^n)$ are in Kac's Table \ref{tab:kac}.
\end{itemize}
\end{proof}
In the following sections \S \ref{sec:binary}, \ref{sec:jordan}, \ref{sec:freudenthal}, \ref{sec:spin11}, we analyze each candidate of Proposition \ref{prop:candidates} by hand to obtain the list of irreducible representations with spherical nilcones.

\section{Binary forms}\label{sec:binary}

\begin{proposition}
For $G=\GL_2$ acting on $S^d\C^2$, $\N(S^d\C^2)$ is $G$-spherical if and only if $d\le4$.
\end{proposition}
\begin{proof}
A degree $d$ binary form $f(x,y) = \sum_{i+j = d} \, c_{ij}x^i y^j$ lies in $\N(S^d\C^2)$ if and only if its orbit closure contains 0, which is in turn equivalent to the existence of a 1-parameter subgroup $\lambda: \Gm \to \SL_2$ such that
$$\underset{t \to 0}{\mathrm{lim}} \, \lambda(t) \cdot f = 0.$$
Up to conjugacy, we may assume without loss of generality that $\lambda(t) = \mathrm{diag}(t^a, t^{-a})$ for some $a > 0$, and by direct calculation
$$\lambda(t) \cdot f(x,y) = \sum_{i+j=d} \, c_{ij} t^{(i-j)a} x^iy^j.$$
This expression limits to 0 as $t \to 0$ if and only if $c_{ij} = 0$ whenever $i \leq j = d-i$, i.e., $i \leq d/2$. But this is equivalent to $x^{\lfloor d/2\rfloor+1}$ dividing $f(x,y)$, so we have established that the nilcone consists of forms with a linear factor of multiplicity $> d/2$. They form a subvariety of dimension $\lceil d/2\rceil+1$, which exceeds $\dim B=3$ for $d\ge5$.

It remains to check $d = 3,4$ since $(G,S^2\C^2)$ is spherical. For $d\in\{3,4\}$ we have $\lfloor d/2\rfloor+1=d-1$, so every $f\in\N(S^d\C^2)$ is $G$-conjugate to an element of $W=\langle x^d,x^{d-1}y\rangle$, which is stable under the Borel subgroup $B\subset G$ fixing the line $\C x$. Hence $G\times^B W\to\N(S^d\C^2)$ is surjective, and it is generically finite because $\dim G/B+\dim W=3=\dim\N(S^d\C^2)$. By Lemmas \ref{lem:finite} and \ref{lem:induction} (with $P=B$) it suffices that $T$ has an open orbit on $W$, which is the case because $T$ acts on $x^d$ and $x^{d-1}y$ by linearly independent characters.
\end{proof}

\section{The Jordan--Kostant--Rallis series}\label{sec:jordan}

We aim to show that the representations
$$(G',V) = (\SL_3,\mathfrak{sl}_3),\ (\Sp_6,\wedge^2_0\C^6) \text{ and } (F_4,\C^{26})$$
have spherical nilcones. In principle, the arguments will apply equally well to
$$(G', V) = (\mathrm{SO}_3, S^2_0\C^3) \sim (\mathrm{SL}_2, S^4\C^2),$$
which was covered by \S \ref{sec:binary}. 

The unifying property among these examples is that there is always an underlying symmetric pair, i.e., a Lie algebra $\mathfrak{G}$ with an involution $\theta$, such that
$$\mathfrak{k} := \mathfrak{G}^\theta$$
is the Lie algebra of the relevant $G'$, and
$$\mathfrak{p} := \mathfrak{G}^{\theta = -1}$$
is the relevant $G'$-representation $V$. Such representations have been analyzed in detail by Kostant--Rallis \cite{KR71} and our analysis will rely on the results therein.

\subsection{Set-up}
Consider the following symmetric pairs
\[
  (\mathfrak{G}, \mathfrak{k} \oplus \mathfrak{p}) = (\mathfrak{sl}_3,\mathfrak{so}_3 \oplus S^2_0\C^3),\quad (\mathfrak{sl}_3\oplus\mathfrak{sl}_3,\mathfrak{sl}_3 \oplus \mathrm{Ad}_{\mathfrak{sl}_3}),\quad (\mathfrak{sl}_6,\mathfrak{sp}_6 \oplus \wedge^2_0\C^6),\quad (\mathfrak{e}_6,\mathfrak{f}_4 \oplus \C^{26}).
\]
We write $K$ for the simple group exponentiating $\mathfrak{k}$, which are the corresponding $G'$ for the representations in the Jordan--Kostant--Rallis series:
$$K = \mathrm{SO}_3, \mathrm{SL}_3, \mathrm{Sp}_6, F_4.$$

Then $\C[\p]^K$ is a polynomial ring with invariants of degrees $2,3$ (Chevalley, see \cite[p.756]{KR71}). By Kostant--Rallis, $\N(\p)$ is closed of codimension $\rk(\mathfrak G,\kk)=2$ in $\p$, and each of its irreducible components contains exactly one $K$-orbit of regular elements \cite[Thm.~3]{KR71}. Moreover, the regular nilpotent elements form a dense open subset of $\N(\p)$ which is a single orbit of the group $K_\theta$ of elements of the adjoint group commuting with $\theta$ \cite[Thm.~6]{KR71}. One verifies readily that $K_\theta$ is the image of $K$ in the adjoint group in the four cases above, so in fact $\mathcal{N}(\mathfrak{p})$ is irreducible and contains a single dense $K$-orbit of regular elements.

Let $e\in\p$ be a regular nilpotent element, and let $(e,h,f)$ be an $\mathfrak{sl}_2$-triple with $h\in\kk$ and $f\in\p$ (such a triple is called \textit{normal}; it exists by \cite[Prop. 4]{KR71}). Write 
$$\kk = \oplus_j \kk_j \, \text{ and }\, \p = \oplus_j \, \p_j$$
for the $\operatorname{ad}h$-eigenspace decompositions of $\kk$ and $\p$, respectively. Let $Q\subset K$ be the parabolic subgroup exponentiating the Lie subalgebra $\kk_{\ge0}$. Since $\operatorname{ad}e$ maps $\mathfrak G_j=\kk_j\oplus\p_j$ onto $\mathfrak G_{j+2}$ for $j\ge-1$ and exchanges $\kk$ and $\p$, it maps $\kk_j$ onto $\p_{j+2}$ for $j\ge0$. Hence $[\kk_{\ge0},e]=\p_{\ge2}$ and $Q\cdot e$ is open in $\p_{\ge2}$, so the map
\[
  K\times^Q\p_{\ge2}\longrightarrow\overline{K\cdot e}=\N(\p)
\]
is surjective.

\begin{lemma}\label{lem:A2grading}
The map $K\times^Q\p_{\ge2}\to\N(\p)$ is generically finite.
\end{lemma}

\begin{proof}
The differential of the map at $(1,e)$ is
\[
  \kk/\kk_{\ge0}\oplus\p_{\ge2}\longrightarrow\p = \p_{<2} \oplus \p_{\geq 2},\qquad (X,y)\longmapsto[X,e]+y.
\]
It is injective, since $\operatorname{ad}e$ maps $\kk_{<0}$ injectively into $\p_{<2}$.
\end{proof}

Let $L$ be the Levi factor of $Q$, exponentiating $\mathfrak{k}_0$. We will now assemble the data necessary to apply Lemma \ref{lem:extraline}. 

\begin{lemma}\label{lem:A2levi}
As $L\times\Gm$-representations ($\Gm$ acting on $\p$ by scaling), $\p_2$ is as follows:
\begin{center}
\begin{tabular}{lll}
\toprule
$K$ & $L$ & $\p_2$ \\
\midrule
$\SO_3$ & $\SO_2$ & $\C$ (weight $2$)\\
$\SL_3$ & $T$ (maximal torus) & $\g_{\alpha_1}\oplus\g_{\alpha_2}$\\
$\Sp_6$ & $\GL_2\times\SL_2$ & $\C^2\otimes\C^2$\\
$F_4$ & $\GL_1\times\Spin_7$ & $\C^8$ (spin)\\
\bottomrule
\end{tabular}
\end{center}
In each case $\p_j=0$ for $j>4$, $\p_4$ is a line, and the one-dimensional subtorus of the center of $L\times\Gm$ acting trivially on $\p_2$ acts non-trivially on $\p_4$.
\end{lemma}

\begin{proof}
Let us first verify that $\mathfrak{p}_2$ is indeed the $L$-representation stated in the table. The first two rows are immediate by inspection.

For $\Sp_6$, let $\omega$ be the symplectic form on $\C^6$ preserved by $\Sp_6$, and for $X\in\mathfrak{sl}_6$ let $X^*$ denote its $\omega$-adjoint, defined by $\omega(Xu,v)=\omega(u,X^*v)$. The involution is $\theta(X)=-X^*$, so that $\kk=\mathfrak{sp}_6=\{X:X^*=-X\}$ and $\p=\{X\in\mathfrak{sl}_6:X^*=X\}$ is the space of traceless $\omega$-self-adjoint endomorphisms; the map $X\mapsto\omega(X\cdot,\cdot)$ identifies $\p$ with $\wedge^2_0(\C^6)^*\simeq\wedge^2_0\C^6$. A regular nilpotent element of $\p$ has Jordan type $(3,3)$, since the Jordan blocks of a nilpotent $\omega$-self-adjoint endomorphism occur in pairs. Then $h$ has eigenvalues $(2,2,0,0,-2,-2)$, with eigenspaces $E_2,E_0,E_{-2}$; since $h\in\mathfrak{sp}_6$, the form $\omega$ pairs $E_j$ with $E_{-j}$, so $E_{\pm2}$ are isotropic and $E_0$ is symplectic. So $L=\GL(E_2)\times\Sp(E_0)$. An element of $\p_2$ maps $E_{-2}$ to $E_0$ and $E_0$ to $E_2$, and its first component is the $\omega$-adjoint of the second, so $\p_2\simeq\mathrm{Hom}(E_0,E_2)\simeq E_2\otimes E_0$. Similarly, $\p_4$ consists of the maps $p\colon E_{-2}\to E_2$ for which $\omega(p\,\cdot,\cdot)$ is skew-symmetric on $E_{-2}$, so $\p_4\simeq\wedge^2E_{-2}^*\simeq\wedge^2E_2$ is a line.

For $F_4$ we use Bourbaki's coordinates \cite[Planche~VIII]{Bou68}: the simple roots are $\alpha_1=\varepsilon_2-\varepsilon_3$, $\alpha_2=\varepsilon_3-\varepsilon_4$, $\alpha_3=\varepsilon_4$ and $\alpha_4=\tfrac12(\varepsilon_1-\varepsilon_2-\varepsilon_3-\varepsilon_4)$, the short roots are $\pm\varepsilon_i$ and $\tfrac12(\pm\varepsilon_1\pm\varepsilon_2\pm\varepsilon_3\pm\varepsilon_4)$, and $\varpi_4^\vee=2\varepsilon_1$. By \cite[Thm.~1 and Table~VII]{Djo88}, there are exactly two nonzero nilpotent $K$-orbits in $\p$; the regular one is orbit no.~2 of that table, whose centralizer in $\kk$ has dimension $28=\dim\kk-24$. The corresponding little $\mathfrak{sl}_2$ has $h=2\varpi_4^\vee$;\footnote{Djokovi\'c records, for each orbit, an $\mathfrak{sl}_2$-triple $(X,H,Y)$ with $X\in\p$ and $H$ in a Cartan subalgebra of $\kk$, i.e.\ a normal triple, so his $H$ is our $h$ up to $K$-conjugacy \cite[\S3 and p.~204]{Djo88}. Some translation to Bourbaki's numbering is needed: his simple roots $\beta_1,\beta_2$ of $F_4$ are short and $\beta_3,\beta_4$ are long \cite[(1) and Table~I]{Djo88}, so $\beta_i=\alpha_{5-i}$ in Bourbaki's numbering, and the highest weight of $\p$ is $\theta_0=2\beta_1+3\beta_2+2\beta_3+\beta_4=\varepsilon_1$ \cite[(4)]{Djo88}. For orbit no.~2, Table~VII gives the coordinates $(4,10,14,16,8)$ of $2\hat H$ on the coroots $\gamma_0^\vee=c+\beta_0^\vee$ and $\gamma_i^\vee=\beta_i^\vee$ ($1\le i\le4$) of the corresponding twisted affine algebra, where $\beta_0^\vee=-\theta_0^\vee$ and $H$ is the image of $2\hat H$ \cite[pp.~199]{Djo88}. Thus $H=-4\theta_0^\vee+10\beta_1^\vee+14\beta_2^\vee+16\beta_3^\vee+8\beta_4^\vee=2(\varepsilon_1-\varepsilon_2-\varepsilon_3+\varepsilon_4)$, which is Weyl-conjugate to $4\varepsilon_1=2\varpi_4^\vee$. The second column of Table~VII gives the weighted Dynkin diagram $2\,0\,0\,0\,0\,2$ of the corresponding $E_6$-orbit, which is that of $2A_2$.} equivalently, $e$ lies in the nilpotent orbit $2A_2$ of $\mathfrak e_6$. (As a consistency check, Lemma~\ref{lem:A2grading} requires $\dim K/Q+\dim\p_{\ge2}=24$; for $h=2\varpi_4^\vee$ this reads $15+9=24$.) So $\operatorname{ad}h$ acts on the root space of $\alpha$ by twice the $\alpha_4$-coefficient of $\alpha$, and $L$ is the Levi factor $\GL_1\cdot\Spin_7$ of the maximal parabolic subgroup attached to $\alpha_4$. The weights of $\p=\C^{26}$ are the $24$ short roots and $0$ (twice), and $\operatorname{ad}h$ acts on a weight space by twice its $\alpha_4$-coefficient. This is $4$ only for $\varepsilon_1$, and $2$ exactly for the eight roots $\tfrac12(\varepsilon_1\pm\varepsilon_2\pm\varepsilon_3\pm\varepsilon_4)$, which are the weights of the spin representation of $\Spin_7$. Hence $\p_4$ is a line and $\p_2=\C^8$.

The vanishing of $\p_j$ for $j>4$ can be verified in each case: the first two rows are clear, the eigenvalues of $h$ on $\C^6$ are $(2,2,0,0,-2,-2)$ for $\Sp_6$, and the short roots of $F_4$ have $\alpha_4$-coefficient at most $2$.

Finally, we prove the last assertion. Since $h$ has integer eigenvalues on the defining representation of $K$ (namely $\C^3$, $\C^3$, $\C^6$, $\C^{26}$), it is the differential of a cocharacter $z\colon\Gm\to K$. Its image is central in $L$, because $\kk_0$ is the centralizer of $h$ in $\kk$, and $z(t)$ acts on $\p_j$ by $t^j$, by the definition of $\p_j$. Let $s$ be the coordinate of the scaling $\Gm$, so that $(z(t),s)\in L\times\Gm$ acts on $\p_j$ by $t^js$. On the one-dimensional central torus $Z=\{(z(t),t^{-2})\}$, this is trivial on $\p_2$ and equal to $t^2$ on $\p_4$. We may now apply Lemma \ref{lem:extraline} for $M=L\times\Gm$, $W=\p_2$ and $\ell=\p_4$: being connected and central, $Z$ lies in every Borel subgroup $B_M$ of $M$ and in fact in $\mathrm{Stab}_{B_M}^\circ(w)$ for any $w \in \mathfrak{p}_2$. Since the character by which $M$ acts on $\p_4$ is nontrivial on $Z$, we may conclude that the action of $L \times \Gm$ on $\mathfrak{p}_2 \oplus \mathfrak{p}_4$ is spherical.
\end{proof}

\begin{theorem}\label{thm:jordan}
For the Jordan--Kostant--Rallis series, $\N(\p)$ is spherical for $G = K \times \Gm$.
\end{theorem}

\begin{proof}
By Lemmas \ref{lem:finite}, \ref{lem:induction} and \ref{lem:A2grading}, it suffices to show that $\p_2\oplus\p_4$ is a spherical $L \times\Gm$-representation. The representation $\p_2$ is spherical by comparison with Kac's list \cite{Kac80}, and  Lemma \ref{lem:extraline} applied with the torus of Lemma \ref{lem:A2levi} allows us to conclude.
\end{proof}

\section{The Freudenthal series}\label{sec:freudenthal}
Our goal now is to show that the four candidates of the Freudenthal series
$$(G',V) = (\Sp_6,\wedge^3_0\C^6), (\SL_6,\wedge^3\C^6), (\Spin_{12},\C^{32}), (E_7,\C^{56})$$
have spherical nilcones. In principle, the arguments will apply equally well to 
$$(G',V) = (\mathrm{SL}_2, S^3\C^2)$$
which was already covered by \S \ref{sec:binary}. We will use structural results of Freudenthal triple systems, the most relevant of which we recall in the following as we need them. For a comprehensive treatment, the reader may wish to consult standard references such as \cite{Fre54, Mey68, Kru07}. 

\subsection{Freudenthal triple systems}
Let $J$ be a cubic Jordan algebra over $\C$ with norm $N$, trace form $T(\cdot,\cdot)$, and adjoint $x\mapsto x^\sharp$. The associated Freudenthal triple system is
\[
  V=\{(\alpha,A,B,\beta):\alpha,\beta\in\C,\ A,B\in J\},
\]
with the quartic form 
\begin{equation}\label{eq:quartic}
  q(\alpha,A,B,\beta)=\bigl(\alpha\beta-T(A,B)\bigr)^2+4\alpha N(A)+4\beta N(B)-4T(A^\sharp,B^\sharp).
\end{equation}
Considering the following cubic Jordan algebras
\begin{equation} \label{equation Jordan algebras}
    J = (\C,x^3), \,  (\mathrm{Sym}_3(\C),\mathrm{det}), \, (\mathrm{Mat}_3(\C),\mathrm{det}), \, (\wedge^2 \C^6,\mathrm{Pf}),  \, \text{Albert algebra},
\end{equation}
we have the corresponding Freudenthal groups (the identity component of the stabilizer in $\mathrm{GL}(V)$ of the quartic form $q$) playing the role of $G'$:
$$(G',V) = (\SL_2,S^3\C^2),  (\Sp_6,\wedge^3_0\C^6), (\SL_6,\wedge^3\C^6), (\Spin_{12},\C^{32}), (E_7,\C^{56}).$$
In each case $\C[V]^{G'}=\C[q]$, so $\N(V)=\{q=0\}$ is an irreducible hypersurface ($q$ is irreducible, since $G'$ is semisimple and has no nonconstant invariants of smaller degree).

$G'$ contains the structure group
$$L = \{g \in \mathrm{GL}(J): g^*N = \chi(g)N \text{ for some } \chi(g)\in\C^\times\},$$
preserving the norm form up to scalars. The structure group $L$ appears as the Levi factor of a maximal (Siegel-type) parabolic subgroup $P$ with abelian unipotent radical $U \simeq J$ as $L$-representations. The Levi subgroups are as follows, in the order of the cubic Jordan algebras \eqref{equation Jordan algebras}:
$$L \simeq \Gm, \, \mathrm{GL}_3,  \, \mathrm{S}(\mathrm{GL}_3 \times \mathrm{GL}_3), \, \mathrm{GL}_6, \, E_6 \cdot \Gm.$$

The cocharacter $\check{\rho}: \Gm \to L$ generating the center of $L$ gives rise to a grading $V=V_3\oplus V_1\oplus V_{-1}\oplus V_{-3}$ with
\[
  V_3=\C\alpha,\qquad V_1=\{B\},\qquad V_{-1}=\{A\},\qquad V_{-3}=\C\beta.
\]
In fact, the (differential of the) cocharacter $\check{\rho}$ can be extended to an $\mathfrak{sl}_2$-triple whose associated parabolic subgroup is $P$, and thus the positive pieces
$$W=V_3\oplus V_1$$
form a $P$-stable subspace. Setting $A = 0$ and $\beta = 0$ in the quartic form \eqref{eq:quartic} we see that $W$ is contained in $\mathcal{N}(V)$. Furthermore, taking a nondegenerate point $w = (\alpha, 0,B,0) \in W$ with $N(B) \neq 0$, we see that
\begin{equation} \label{equation dqdb}
    \frac{\partial q}{\partial \beta}\bigg|_w = 4N(B) \neq 0
\end{equation}
hence $w$ is a smooth point of $\mathcal{N}(V)$.
\begin{lemma}\label{lem:fts}

$G\cdot W=\N(V)$, and $G\times^{P\cdot\Gm}W\to\N(V)$ is generically finite.
\end{lemma}
\begin{proof}
The points of $\mathcal{N}(V)$ with $dq\neq0$ (the elements of rank $3$) form a single $G$-orbit \cite[\S 3.3]{Kru07}, which is therefore the open orbit of $\N(V)$. Since $W$ contains such points by \eqref{equation dqdb}, and since $G\cdot W$ is closed (it is the image of $G\times^{P\cdot\Gm}W$, and $G/P\cdot\Gm$ is complete), we see that $G \cdot W  = \mathcal{N}(V)$. Finally, by a dimension count 
\[
  \dim G\times^{P\cdot\Gm}W=(\dim G - \dim P\cdot\Gm)+(1+\dim J)=2\dim J + 1=\dim\N(V)
\]
we see that $G \times^{P\cdot\Gm} W \to \N(V)$ is generically finite.
\end{proof}

\begin{theorem}\label{thm:freudenthal}
For the Freudenthal series, $\N(V)$ is spherical for $G=G'\cdot\Gm$.
\end{theorem}

\begin{proof}
By Lemmas \ref{lem:finite}, \ref{lem:induction} and \ref{lem:fts}, it suffices to show that $W=V_3\oplus V_1$ is a spherical representation for $L\times\Gm$. As an $L \times \Gm$-representation, $V_1\simeq J$ is spherical by Kac's list \cite{Kac80}:
\[
  (\Gm,\C),\quad (\GL_3,S^2\C^3),\quad (\GL_3\times\GL_3,\C^3\otimes\C^3),\quad (\GL_6,\wedge^2\C^6),\quad (\Gm\times E_6,\C^{27}).
\]
The cocharacter $\check{\rho}$ acts on $V_1$ by weight 1 and on $V_3$ by weight 3, while the scaling $\Gm$ acts on both summands by weight 1. So the subtorus $\{(\check{\rho}(t),s):ts=1\} \subset L \times \Gm$ acts trivially on $V_1$ and by $t^2$ on $V_3$, and we may apply Lemma \ref{lem:extraline} to conclude.
\end{proof}

\section{The spin representation of \texorpdfstring{$\Spin_{11}$}{Spin(11)}}\label{sec:spin11}

\begin{theorem}
$\N(\C^{32})$ is spherical for $\Spin_{11}\times\Gm$.
\end{theorem}

\begin{proof}
The $\Spin_{11}$-invariants of the spin representation $\C^{32}$ are generated by the restriction of the invariant quartic of $\Spin_{12}$ \cite[Prop. 3,6]{Igu70}, so the nilcones coincide. Let $P\subset\Spin_{12}$ be the parabolic of Lemma \ref{lem:fts}, the stabilizer of a maximal isotropic subspace $L\subset\C^{12}$. Let $v\in\C^{12}$ be an anisotropic vector, realizing $$\Spin_{11}=\operatorname{Stab}(v) \subset \Spin_{12}.$$

The map $L\mapsto L\cap v^\perp$ identifies one family of maximal isotropic subspaces of $\C^{12}$ with the maximal isotropic subspaces of $v^\perp\simeq\C^{11}$, $\Spin_{11}$-equivariantly. So $\Spin_{11}$ acts transitively on $\Spin_{12}/P$, and $\Spin_{11}\cap P=P_5$ is a parabolic with Levi factor $L_5 = \GL_5$. Hence $$\Spin_{11}\cdot W=\Spin_{12}\cdot W=\N(\C^{32}).$$ 
Since $\dim\Spin_{11}/P_5+\dim W=15+16=31=\dim\N$, the map $\Spin_{11}\times^{P_5}W\to\N$ is generically finite.

Towards applying Lemma \ref{lem:extraline}, we analyze the structure of $W$ as an $L_5 \times \Gm$-representation. Up to twisting by a character of $L_5$, which does not change the image of $L_5\times\Gm$ in $\GL(W)$ because of the scaling $\Gm$, we have
\[
  W=\wedge^3\C^5\oplus\wedge^4\C^5\oplus\wedge^5\C^5
\]
with $\Gm$ acting by scaling on all summands, and $\C^5$ being the standard representation of $L_5$. Note then that $W$ is the direct sum of $W' = \wedge^3 \C^5 \oplus \wedge^4 \C^5$ with the line $\wedge^5\C^5$, on which $L_5\times\Gm$ acts by the character $\theta=\mathrm{det}_{\mathrm{GL}_5} \times \mathrm{std}_{\Gm}$. The former is spherical (although \textit{reducible}) by the second line of \cite[Table II]{BR96}, see also \cite[Thm. 2.5]{Lea98}; we demonstrate the same fact by an explicit computation, which we need anyway in order to apply Lemma \ref{lem:extraline} for the extra line $(\theta,\wedge^5 \C^5)$.

Let $e_1,\dots,e_5$ be a basis of $\C^5$, let $B_5\subset L_5$ be the upper triangular Borel, stabilizing the flag $(\langle e_1,\dots,e_i\rangle)_{1\le i\le5}$. In the following we write $e_{ijk}=e_i\wedge e_j\wedge e_k$ and $e_{ijkl}=e_i\wedge e_j\wedge e_k\wedge e_l$ for monomials in the exterior algebra. Consider the element
\[
  w'=e_{123}+e_{125}+e_{345}+e_{1245}+e_{2345}\in W'.
\]
Let $X=\big(\sum_{i\le j}a_{ij}E_{ij},\, b\big)$ be an element of the Lie algebra of $B_5\times\Gm$, where $E_{ij}$ is the elementary matrix with only a 1 at the $(i,j)$th matrix entry, and $b$ is the derivative of the scaling coordinate. The coefficients of $X\cdot w'$ along
\[
  e_{1345},\ e_{145},\ e_{135},\ e_{134},\ e_{245},\ e_{235},\ e_{234},\ e_{124},\ e_{1235},\ e_{1234}
\]
can be computed to be $a_{12}$, $a_{13}$, $-a_{14}$, $a_{15}$, $a_{23}$, $-a_{24}$, $a_{25}$, $a_{45}$, $a_{14}+a_{34}$ and $-a_{15}-a_{35}$, respectively. So $X\cdot w'=0$ forces all of these coefficients to vanish, and $X$ has to be diagonal. Considering next the coefficients along the five components $e_{123},e_{125},e_{345},e_{1245},e_{2345}$ of $w'$ gives the equations
\[
\begin{gathered}
  a_{11}+a_{22}+a_{33}+b=0,\qquad a_{11}+a_{22}+a_{55}+b=0,\qquad a_{33}+a_{44}+a_{55}+b=0,\\
  a_{11}+a_{22}+a_{44}+a_{55}+b=0,\qquad a_{22}+a_{33}+a_{44}+a_{55}+b=0,
\end{gathered}
\]
whose solutions are $a_{11}=a_{33}=a_{55}=-b/2$ and $a_{22}=a_{44}=0$. Hence the stabilizer of $w'$ in $B_5\times\Gm$ is one-dimensional, its orbit has dimension $16-1=15=\dim W'$ and is therefore open, and the identity component of the stabilizer is the torus
\[
  Z=\big\{\big(\operatorname{diag}(t,1,t,1,t),\,t^{-2}\big):\ t\in\C^\times\big\},
\]
which fixes each of the five components of $w'$. The character $\theta$ restricts to $Z$ as $t\mapsto t^3\cdot t^{-2}=t$, which is nontrivial. By Lemma \ref{lem:extraline}, $W=W'\oplus\wedge^5\C^5$ is a spherical $L_5\times\Gm$-representation, and we conclude by Lemmas \ref{lem:finite} and \ref{lem:induction}.
\end{proof}

\section{Proof of Theorem \ref{thm:main}}
Suppose $\N(V)$ is spherical. Then Proposition \ref{prop:NC} holds, so $(G',V)$ is one of the candidates of Proposition \ref{prop:candidates}. The binary forms with $d\ge5$ are excluded by \S\ref{sec:binary}. All remaining candidates have spherical nilcone:
\begin{itemize}
\item $(\mathrm{SL}_2,S^3\C^2)$ and $(\mathrm{SL}_2,S^4\C^2)$ by \S\ref{sec:binary}.
\item $(\mathrm{SL}_3,\mathfrak{sl}_3)$, $(\mathrm{Sp}_6,\wedge^2_0\C^6)$ and $(F_4,\C^{26})$ by Theorem \ref{thm:jordan};
\item $(\mathrm{Sp}_6,\wedge^3_0\C^6)$, $(\mathrm{SL}_6,\wedge^3\C^6)$, $(\Spin_{12}, \C^{32})$, and $(E_7,\C^{56})$ by Theorem \ref{thm:freudenthal};
\item the spin representation $(\Spin_{11}, \C^{32})$ by \S\ref{sec:spin11};

\end{itemize}
None of them are spherical since they do not appear in Kac's list. \qed

\section{Semisimple groups}\label{sec:semisimple}
Throughout this section $$G'=G_1\times\dots\times G_k$$
with $k\ge2$ and each $G_i$ simple. We write the representation under consideration ias $$V=V_1\otimes\dots\otimes V_k$$
with each $V_i$ a nontrivial irreducible $G_i$-representation, and we set as before $G=G'\cdot\Gm$ with $\Gm$ scaling $V$. Our goal is to prove Theorem \ref{thm:B}, treating the complementary case of semisimple groups.

Conceptually, although we do not use this structure in the following, one may regard the Type (2) cases $(\SL_2 \times \SO_m, \C^2 \otimes \C^m)$ as an extension of the Freudenthal series in \S \ref{sec:freudenthal}.\footnote{Consider the reducible cubic Jordan algebras
$$J_m = \C\oplus (\C^{m-2},Q_{m-2}),$$
where $Q_{m-2}$ is the nondegenerate quadratic form on $\C^{m-2}$, with associated bilinear form $B_{m-2}$ (so that $Q_{m-2}(x)=B_{m-2}(x,x)$), and the cubic norm of $J_m$ is $$N(a,x)=a\,Q_{m-2}(x).$$
We identify $J_m$ with its dual by the pairing
$$T((a,x),(b,y))=ab+2B_{m-2}(x,y).$$
The corresponding adjoint, characterized by $$T(A^\sharp,Y)=\frac{d}{d\epsilon}N(A+\epsilon Y)|_{\epsilon=0},$$ 
is $(a,x)^\sharp=(Q_{m-2}(x),ax)$, and it satisfies $A^{\sharp\sharp}=N(A)A$. For $A=(a,x)$ and $B=(b,y)$, the quartic form \eqref{eq:quartic} on $V=\C\oplus J_m\oplus J_m\oplus\C$ becomes
\[
\begin{aligned}
q={}&\big(\alpha\beta-ab-2B_{m-2}(x,y)\big)^2+4\alpha a\,Q_{m-2}(x)+4\beta b\,Q_{m-2}(y)\\
&-4Q_{m-2}(x)Q_{m-2}(y)-8ab\,B_{m-2}(x,y).
\end{aligned}
\]
Now let $\C^m=\C e\oplus\C^{m-2}\oplus\C f$ with the quadratic form $Q_m(pe+u+rf)=pr-Q_{m-2}(u)$ and its associated bilinear form $B_m$, and let $f_1,f_2$ be the standard basis of $\C^2$. Expanding, one checks that the isomorphism
$$V\longrightarrow\C^2\otimes\C^m,\qquad (\alpha,(a,x),(b,y),\beta)\longmapsto f_1\otimes(\alpha e+y+af)+f_2\otimes(be+x+\beta f)$$
carries $q$ to the discriminant of the binary quadratic form $(s,t)\mapsto Q_m(sw_1+tw_2)$, where $w=f_1\otimes w_1+f_2\otimes w_2$:
$$q(w)=4\big(B_m(w_1,w_2)^2-Q_m(w_1)\,Q_m(w_2)\big).$$
Thus $G' = \mathrm{SL}_2 \times \mathrm{SO}_m$ preserves $q$ (one can check that its image is the neutral component of the stabilizer of $q$ in $\GL(V)$). Under this isomorphism, the grading of \S\ref{sec:freudenthal} is given by the cocharacter acting by $t,t^{-1}$ on $f_1,f_2$ and by $t^2,1,t^{-2}$ on $e,\C^{m-2},f$, respectively. In particular, $$W=V_3\oplus V_1=(f_1\otimes\ell^\perp)\oplus(f_2\otimes\ell)$$ with $\ell=\C e$ is the analogous subspace identified in \S\ref{sec:freudenthal}.} The case of $m=4$ is special, where $V = \C^2\otimes\C^2\otimes\C^2$ as a representation of $\mathrm{SL}_2 \times \mathrm{SO}_4 \sim \mathrm{SL}_2^{\times 3}$. 

There is an exceptional example of Type (3), the representation $(\mathrm{SL}_2 \times \Spin_7, \C^2 \otimes \C^8)$, which can be understood as follows. $\mathrm{Spin}_7$ acts transitively on orthonormal $2$-frames in $\C^8$, so its invariants on $\C^2 \otimes \C^8$ are the same as those of $\SO_8$. As a variety, $\N(V)$ is therefore the quartic of Type (2) with $m=8$, now spherical for the smaller group $(\SL_2\times\Spin_7)\cdot \Gm \subset (\SL_2 \times \SO_8) \cdot \Gm$.

\subsection{Two reduction lemmas}
Given a cocharacter $\lambda$ of $G'$ and $V$ a $G'$-representation, consider the subspace
$$V_{\lambda > 0} := \bigoplus_{n>0}\big\{v \in V: \lambda(t) v = t^n v \big\}.$$
Note that for $v\in V_{\lambda>0}$ we have $\lambda(t)v\to0$ as $t\to0$, so every $G'$-invariant takes the same value at $v$ and at $0$. Consequently, $V_{\lambda > 0} \subset \N(V)$. We will use this fact, along with Lemmas \ref{lem:closed}, \ref{lem:finite}, and \ref{lem:induction} in establishing two useful reduction lemmas. 

The first lemma tells us that in order for $\N(V)$ to be spherical, it is necessary that dropping any tensor component of $V$ results in a multiplicity-free representation already in Kac's list. 
\begin{lemma}\label{lem:deletion}
Suppose $\N(V)$ is spherical, and fix some index $j \in [1,k]$. Then the representation $\bigotimes_{i\ne j}V_i$ is multiplicity-free for the group $\big(\prod_{i\ne j}G_i\big)\cdot\Gm$.
\end{lemma}
\begin{proof}
We set $j = 1$ without loss of generality. Let $\ell_1\subset V_1$ be the highest weight line, and let $P_1\subset G_1$ be its stabilizer, a parabolic subgroup with Levi factor $L_1$. Consider the vector space 
$$W := \ell_1 \otimes \bigotimes_{i > 1} \, V_i \subset V$$
which is contained in $V_{\lambda >0}$ for $\lambda$ a regular dominant cocharacter of $G_1$. Thus, $W \subset \N(V)$ by the discussion preceding this lemma. 

Furthermore, $W$ is stable under $P = P_1 \times \prod_{i > 1} \, G_i$, and we consider the map 
$$
    \pi: G \times^{P \times \Gm} W \longrightarrow \N(V).
$$
Since a nonzero vector $w \in W$ can always be written as $v_1 \otimes u$ for $v_1 \in \ell_1$ nonzero and $u \in \otimes_{i>1}V_i$, we have $g w \in W$ implies $g \in P \times \Gm$. In particular, $\pi$ is injective away from the zero section, hence birational onto its image. Its image is a $G$-stable closed subvariety of $\N(V)$, hence spherical by Lemma \ref{lem:closed}, so by Lemma \ref{lem:finite} we see that $G \times^P W$ is $G$-spherical, and by Lemma \ref{lem:induction} we see that $W$ is spherical for $(L_1 \times \prod_{i > 1} G_i) \times \Gm$. Since $L_1$ acts on $W$ by a character, we deduce that $\otimes_{i>1} \, V_i$ is spherical as a $(\prod_{i > 1} G_i \times \Gm)$-representation, as we wanted to show. 
\end{proof}

For the second reduction lemma, we use a similar technique as the previous: this time, instead of isolating a highest weight line in a distinguished $V_j$, we may isolate a \textit{highest weight space} $(\otimes_{i \neq j} \, V_i)_{\lambda>0}$ with respect to some cocharacter $\lambda$ valued in $\prod_{i \neq j} G_i$, defined as the subspace with maximal $\lambda$-weight. 

\begin{lemma}\label{lem:L1}
Let $G'$ be a semisimple algebraic group, and let $V$ be an irreducible $G'$-representation with $G$-spherical nilcone. Write $V=V_1\otimes W$, where $W$ is a representation for $H=\prod_{i\ge2}G_i$. Let $\lambda$ be a nontrivial cocharacter of $H$ and suppose that its highest weight space $L\subset W$ has dimension $d \in [2, \dim V_1]$. Then $V_1\otimes\C^d$ is multiplicity-free for $G_1\times\GL_d$. In particular, inspecting Kac's classification (Type (1) in the statement of Theorem \ref{thm:B}):
\begin{itemize}
\item $(G_1,V_1)$ is $(\SL_n,\C^n)$ or $(\Sp_{2n},\C^{2n})$;
\item if $d\ge4$, then $(G_1,V_1)$ is not $(\Sp_{2n},\C^{2n})$ with $n\ge3$.
\end{itemize}
\end{lemma}
\begin{proof}
Let $P\subset H$ be the stabilizer of $L$. It contains the parabolic subgroup defined by $\lambda$, so it is parabolic, and its unipotent radical acts trivially on $L$. Since $\lambda$ is nontrivial and $H$ is semisimple, its weights on $W$ are not all zero and sum to zero, so the highest one is positive, and the subspace $Y=V_1\otimes L$ is contained in $V_{\lambda>0}\subset\N(V)$. 

Since $d\le\dim V_1$, a generic $y\in Y$, viewed as a map $V_1^*\to W$, has image of full rank equal to $L$. So if $g=(g_1,h,t)\in G_1 \times H \times \Gm$ maps a generic $y\in Y$ into $Y$, then $h(L)$, which is the image of $gy$, is contained in $L$; hence $h(L)=L$, i.e., $h\in P$. We may thus consider the birational map $$G\times^{G_1\times P\times\Gm}Y\to\overline{G\cdot Y}$$
and apply Lemmas \ref{lem:closed}, \ref{lem:finite} and \ref{lem:induction}, to deduce that $Y$ is spherical for $G_1$ times a Levi factor of $P$ times $\Gm$. Hence it is spherical for the larger group $G_1\times\GL(L)\times\Gm$. Kac's list of multiplicity-free representations for non-simple groups now gives the claims.
\end{proof}

In the context of the preceding proof, let $(H, W)$ be an entry of Table \ref{tab:kac} with $\rk H \ge 2$, highest weight $\varpi = \sum c_i\varpi_i$ (expressed in fundamental weights $\varpi_i$), and take a $j$ with $c_j \geq 1$. Let $\lambda = \sum_{i\neq j} \varpi_i^\vee$, so that the weights of $W$ on which $\lambda$ is maximal are $\varpi, \varpi-\alpha_j, \ldots, \varpi-c_j\alpha_j$. So the highest weight space $L$ associated to this cocharacter $\lambda$ is the representation $(\mathrm{SL}_2,S^{c_j}\C^2)$, with the copy of $\mathrm{SL}_2$ associated to $\alpha_j$. Furthermore, $d = c_j+1$ which, inspecting Table \ref{tab:kac}, gives $2 \leq d \leq 3$ since the possible $c_j$'s are either 1 or 2.

\subsection{Proof of Theorem \ref{thm:B}}
The proof of Theorem \ref{thm:B} proceeds in four steps:
\begin{itemize}
    \item In \S \ref{subsubsection number of factors} we observe that the number of simple factors of $G'$ must be at most 3.
    \item In \S \ref{subsubsection reduction} we use Lemma \ref{lem:L1} to show that, unless one of the factors is $(\SL_2,\C^2)$, every factor acts by a standard representation of $\SL$ or $\Sp$. This settles the case of three factors, and leaves two families with two factors: $\SL_2\times H$ acting on $\C^2\otimes W$, and pairs of standard representations of $\SL$ and $\Sp$.
    \item In \S\S \ref{subsubsection case alpha}--\ref{subsubsection symplectic} we treat these two families, by comparing the generic stabilizers computed by \`Elashvili \cite{Ela72b} with Proposition \ref{prop:NC}, and by exhibiting explicit subspaces of $\N(V)$, as in the proofs of Lemmas \ref{lem:deletion} and \ref{lem:L1}.
    \item In \S \ref{subsubsection positive} we show that the nilcones of Types (2) and (3) are spherical.
\end{itemize}
\subsubsection{Number of factors.}\label{subsubsection number of factors} First of all, since Kac's list contains no representations with three or more simple factors, by Lemma~\ref{lem:deletion} we know that $k\le3$. If $k=3$, every pair $V_i\otimes V_j$ is in Kac's list. Hence every factor is $(\SL_n,\C^n)$ or $(\Sp_{2n},\C^{2n})$, and $\Sp_{2n}$ can appear at most once for $n\ge2$.

\subsubsection{Reduction by Lemma \ref{lem:L1}.}\label{subsubsection reduction}
We say that a factor is \emph{standard} if it is $(\SL_n,\C^n)$ or $(\Sp_{2n},\C^{2n})$. Note that the proof of Lemma \ref{lem:L1} does not use that $G_1$ is simple: it applies verbatim when $V_1$ is replaced by the tensor product of the representations of some of the factors, and $H$ by the product of the others.

\begin{lemma}\label{lem:reduction}
Suppose that $\N(V)$ is spherical.
\begin{enumerate}
\item If $k=3$, then $(G',V)$ is $(\SL_2\times\SL_2\times\SL_2,\C^2\otimes\C^2\otimes\C^2)$.
\item If $k=2$ and $\rk G_2\ge2$, then $(G_1,V_1)$ is standard.
\end{enumerate}
\end{lemma}
\begin{proof}
(1) By \S\ref{subsubsection number of factors}, every factor is standard. Suppose that $G_3$, say, has rank at least $2$. A cocharacter of $G_3$ whose top eigenspace is a plane in $V_3$ gives $d=2$, and Lemma \ref{lem:L1}, applied to $V_1\otimes V_2$ in place of $V_1$, shows that $V_1\otimes V_2\otimes\C^2$ is multiplicity-free for $G_1\times G_2\times\GL_2$. This contradicts Kac's classification, which contains no multiplicity-free representation of a group with three simple factors. Hence every factor has rank one, i.e.\ is $(\SL_2,\C^2)$, and $(G',V)$ is the triple product.

(2) By Lemma \ref{lem:deletion}, $(G_2,V_2)$ appears in Table \ref{tab:kac}, so the construction following Lemma \ref{lem:L1} gives a top eigenspace of dimension $d\in\{2,3\}$. If $\dim V_1\ge3$, then Lemma \ref{lem:L1} shows that $(G_1,V_1)$ is standard; if $\dim V_1=2$, then $(G_1,V_1)=(\SL_2,\C^2)$.
\end{proof}

Now let $k=2$. By Lemma \ref{lem:deletion} both factors appear in Table \ref{tab:kac}, and applying Lemma \ref{lem:reduction}(2) in both directions, we reduce to the following cases:
\begin{enumerate}
\item[($\alpha$)] both factors are $\SL_2$, acting on $\C^2$ or $S^2\C^2$;
\item[($\beta$)] $(G_1,V_1)=(\SL_2,\C^2)$ and $\rk G_2\ge2$;
\item[($\gamma$)] both factors are standard of rank at least $2$.
\end{enumerate}

\subsubsection{Case ($\alpha$)}\label{subsubsection case alpha} Note that $\C^2\otimes\C^2$ is multiplicity-free and $\C^2\otimes S^2\C^2$ is of Type (2), with $m=3$. Finally we consider $(\SL_2 \times \SL_2,S^2\C^2\otimes S^2\C^2)$, which is isogenous to $\SO_3\times\SO_3$ acting on $3\times3$ matrices by $(g,h) \cdot M = gMh^{-1}$. If $(g,h)$ fixes a generic $M$, then $g$ commutes with $MM^t$, which has distinct eigenvalues, and $h=M^{-1}gM$; so the generic stabilizer is finite, and Proposition \ref{prop:NC} disqualifies it.

\subsubsection{Case ($\beta$).}\label{subsubsection pencils}
Suppose $G'=\SL_2\times H$ and $V=\C^2\otimes W$ with $(H,W)$ in Table \ref{tab:kac} and $\rk H\ge2$. If $(H,W)$ is $(\SL_n,\C^n)$ or $(\Sp_{2n},\C^{2n})$, then $V$ is multiplicity-free. If $(H,W)$ is $(\SO_m, \C^m)$ (which covers $(\Sp_4,\wedge^2_0\C^4)$ when we take $m = 5$, and $(\SL_4,\wedge^2\C^4)$ when we take $m = 6$), then $V$ is of Type (2), and if $(H,W)$ is $(\Spin_7,\C^8)$, then $V$ is of Type (3). The remaining entries of Table \ref{tab:kac} are listed in Table \ref{tab:pencils}, with their generic stabilizers $\mathfrak h$ of $G'$ on $V$ (the data is collected from  \cite[Table~6]{Ela72b}). 

In each case above the horizontal line, $\dim\mathfrak h<|\Phi^+|-1$ so Proposition \ref{prop:NC} disqualifies them.
The two rows marked `---' are elementary.\footnote{For $(\mathrm{SL}_n, S^2\C^n)$ (with $n \geq 3$): a generic pencil of quadratic forms is simultaneously diagonalizable, with $n$ distinct singular members. The $\SL_2$-component of a stabilizing group element permutes these $n \geq 3$ points of $\mathbf{P}^1$, so it lies in a finite group, and the $\SL_n$-component is determined up to diagonal matrices with entries $\pm 1$.}

\begin{table}[ht]
\centering
\renewcommand{\arraystretch}{1.2}
\begin{tabular}{lllcc}
\toprule
$(H,W)$ & $\mathfrak h$ & \cite[Table~6]{Ela72b} & $\dim\mathfrak h$ & $|\Phi^+|-1$\\
\midrule
$(\SL_n,S^2\C^n)$, $n\ge3$ & $0$ & --- & $0$ & $\binom n2$\\
$(\SL_n,\wedge^2\C^n)$, $n\ge5$ odd & $\mathfrak{sl}_2\ltimes S^{n-2}\C^2$ & row 1 & $n+2$ & $\binom n2$\\
$(\SL_n,\wedge^2\C^n)$, $n\ge6$ even & $\mathfrak{sl}_2^{\oplus n/2}$ & row 2 & $\frac{3n}2$ & $\binom n2$\\
$(\Spin_9,\C^{16})$ & $\mathfrak{sl}_3\oplus\mathfrak t_1$ & row 5 & $9$ & $16$\\
$(\Spin_{10},\C^{16})$ & $\mathfrak g_2\oplus\mathfrak{sl}_2$ & row 6 & $17$ & $20$\\
$(G_2,\C^7)$ & $\mathfrak{sl}_2\oplus\mathfrak t_1$ & row 8 & $4$ & $6$\\
$(E_6,\C^{27})$ & $\mathfrak{so}_8$ & row 10 & $28$ & $36$\\
\midrule
$(\Spin_7,\C^8)$ & $\mathfrak{sl}_3\oplus\mathfrak t_1$ & row 4 & $9$ & $9$\\
$(\SO_m,\C^m)$ & $\mathfrak{so}_{m-2}\oplus\mathfrak{so}_2$ & --- & $\binom{m-2}2+1$ & $|\Phi^+(\SO_m)|$\\
\bottomrule
\end{tabular}
\vspace{0.2cm}
\caption{Generic stabilizers of $\SL_2\times H$ on $\C^2\otimes W$. The pairs below the line, of Types (3) and (2), satisfy the bound of Proposition \ref{prop:NC}, and their nilcones are spherical by \S\ref{subsubsection positive}.}\label{tab:pencils}
\end{table}

\subsubsection{Case $(\gamma)$.}\label{subsubsection symplectic}
In case ($\gamma$), the (standard) representations of $\SL_n\times\SL_m$, $\SL_3\times\Sp_{2m}$ and $\SL_n\times\Sp_4$ are multiplicity-free. Otherwise $(G',V)$ is $\SL_n\times\Sp_{2m}$ with $n\ge4$ and $m\ge3$, or $\Sp_{2n}\times\Sp_{2m}$ with $2\le n\le m$. If $m\ge3$, the second part of Lemma \ref{lem:L1}, applied to $G_1=\Sp_{2m}$, excludes the partners with a top eigenspace of dimension $4$, namely $\SL_n$ with $n\ge5$ and $\Sp_{2n}$ with $n\ge4$. Applied instead to $G_1 = \mathrm{Sp}_{2n}$ with $n \geq 3$ and to a cocharacter of $\mathrm{Sp}_{2m}$ whose top eigenspace is an isotropic 4-plane (which exists when $m \geq 4$), it also excludes $\Sp_{2n} \times \Sp_{2m}$ with $n \geq 3$ and $m \geq 4$. What remains as candidates in case $(\gamma)$ are
\begin{equation}\label{eq:symplectic-families}
  \SL_4\times\Sp_{2m}\ (m\ge3),\qquad \Sp_4\times\Sp_{2m}\ (m\ge2),\qquad \Sp_6\times\Sp_6,
\end{equation}
all of which we will disqualify.

Write $(K,\C^q)$ for the first factor, so that $q\in\{4,6\}$ and $2m\ge q$. A generic element of $V=\C^q\otimes\C^{2m}$ is an injective map $\C^{q*}\to\C^{2m}$ whose image $U$ is symplectic. Its stabilizer acts on $U^\perp$ through $\Sp(U^\perp)$, and on $U$ through the stabilizer in $K$ of the pulled-back symplectic form, a generic element of $\wedge^2\C^q$. So by \cite[Thm.~6]{Ela72b}, the Lie algebras of the generic stabilizers are
\[
  \mathfrak h=\mathfrak{sp}_{2m-q}\oplus (\mathfrak{sp}_4, \mathfrak{sp}_2^{\oplus 2}, \text{ and } \mathfrak{sp}_2^{\oplus 3}),
\]
where the second summand has dimensions $10$, $6$ and $9$, for $K=\SL_4$, $\Sp_4$ and $\Sp_6$ respectively. In the range where
$$m < q \leq 2m,$$
Proposition \ref{prop:NC} disqualifies these representations:
\begin{center}
\renewcommand{\arraystretch}{1.15}
\begin{tabular}{lcccccc}
\toprule
$(G',V)$ & $\SL_4\times\Sp_6$ & $\Sp_4\times\Sp_4$ & $\Sp_4\times\Sp_6$ & $\Sp_6\times\Sp_6$ & $\Sp_6\times\Sp_8$ & $\Sp_6\times\Sp_{10}$\\
\midrule
$\dim\mathfrak h$ & $13$ & $6$ & $9$ & $9$ & $12$ & $19$\\
$|\Phi^+|-1$ & $14$ & $7$ & $12$ & $17$ & $24$ & $33$\\
\bottomrule
\end{tabular}
\end{center}

It remains to treat $\mathrm{SL}_4 \times \Sp_{2m}$ and $\Sp_4 \times \Sp_{2m}$ for $m \geq 4$. For uniformity of notation, we let $K = \SL_4, \Sp_4$ be the first factor, as before. In order to disqualify these cases, we will exhibit an explicit subspace $Y \subset \N(V)$ and a parabolic $P \subset G$ so that
$$G \times^{P \times \Gm} Y \longrightarrow \N(V)$$
is birational onto its image. By Lemmas \ref{lem:closed}, \ref{lem:finite} and \ref{lem:induction}, it suffices to then show that $Y$ is not spherical under the combined action of the Levi subgroup $L$ and the scaling $\Gm$. 

To this end, write $V = \mathrm{Hom}(\C^4, \C^{2m})$, and choose a plane $E \subset \C^4$ with a complement $F$, both assumed to be Lagrangian in the $K = \mathrm{Sp}_4$-case. We choose an isotropic plane $I \subset \C^{2m}$ with an isotropic complement $I'$ of $I^\perp$ as well, and set $W_0 = (I \oplus I')^\perp$, which is symplectic of dimension $2m-4 \geq 4$. Consider
$$Y = \big\{v \in V: v(E) \subset I, v(\C^4) \subset I^\perp\big\} = \mathrm{Hom}(E,I) \oplus \mathrm{Hom}(F,I) \oplus \mathrm{Hom}(F, W_0).$$
We write $Y \ni v \leftrightarrow (v_1,v_2,v_3)$ with respect to this decomposition.

Note that $Y = V_{\lambda > 0}$ for the cocharacter $\lambda$ acting with weights $1,-1$ on $E,F$ and with weights $2,0,-2$ on $I,W_0,I'$, respectively, so $Y \subset \N(V)$. It is stable under $P_E \subset K$ and $P_I \subset \Sp_{2m}$, the stabilizers of $E$ and $I$, respectively. The Levi factor of $P = P_E \times P_I$ is
$$L = L_E \times \mathrm{GL}(I) \times \Sp(W_0)$$
with $L_E$ the Levi factor of $P_E$. For a generic $v \in Y$, the component $v_1$ is an isomorphism and $v_3$ is injective with symplectic image, so that $v(\C^4) = I \oplus v_3(F)$, the radical of the symplectic form on $v(\C^4)$ is $I$, and $v^{-1}(I)=E$. 

We claim that if $g\in G$ and $gv\in Y$ for a generic $v \in Y$, then $g \in P\times\Gm$. To see this, first write $g = (k,h,t) \in K \times \Sp_{2m} \times \Gm$. Since $gv = t \cdot h \circ v \circ k^{-1}$ is injective and $gv(E) \subset I$, we have $gv(E) = I$. The radical of the symplectic form $\omega$ of $\C^{2m}$ on $gv(\C^4) = hv(\C^4)$ is $h(I)$. Since $I \subset gv(\C^4) \subset I^\perp$, the subspace $I$ is contained in this radical, so $h(I) = I$. Then $(gv)^{-1}(I) = k \cdot v^{-1}(I) = kE$, and this contains $E$ because $gv(E) = I$. Comparing dimensions, we see that $kE = E$ so $g \in P \times \Gm$. Thus, the map
$$G \times^{P \times \Gm} Y \longrightarrow \overline{G \cdot Y}$$
is birational onto a $G$-stable closed subvariety of $\N(V)$. If $\N(V)$ were spherical, Lemmas \ref{lem:closed}, \ref{lem:finite} and \ref{lem:induction} would give an open $B_L$-orbit on $Y$, where $B_L$ is a Borel subgroup of $L \times \Gm$. We derive a contradiction in each case:
\begin{itemize}
    \item If $K=\SL_4$, then $L_E=S(\GL(E)\times\GL(F))$. We produce a nonconstant $B_L$-invariant rational function on $Y$, which would demonstrate that $B_L$ does not act with a dense orbit on $Y$. Write $b\in L\times\Gm$ as $b=(k_E,k_F,h_I,h_0,t)$ with $(k_E,k_F)\in L_E$, $h_I\in\GL(I)$, $h_0\in\Sp(W_0)$ and $t\in\Gm$. Since $bv=t\,h\circ v\circ k^{-1}$ and $b$ preserves $E,F,I,W_0$, we have
    $$(bv)_1=t\,h_Iv_1k_E^{-1},\qquad (bv)_2=t\,h_Iv_2k_F^{-1},\qquad (bv)_3=t\,h_0v_3k_F^{-1}.$$
    Let $E_1\subset E$, $F_1\subset F$ and $I_1\subset I$ be the lines fixed by $B_L$, and let $\xi\in W_0^*$ be an eigenvector of the Borel subgroup of $\Sp(W_0)$ contained in $B_L$, so that $\xi\circ h_0\in\C^\times\xi$ for $b\in B_L$. On the open subset of $Y$ where $v_2$ is invertible and $\xi\circ v_3\neq0$, put
    $$\ell_1(v)=F_1,\quad \ell_2(v)=v_2^{-1}(I_1),\quad \ell_3(v)=v_2^{-1}v_1(E_1),\quad \ell_4(v)=\ker(\xi\circ v_3)\ \in\mathbf P(F).$$
    For $b\in B_L$, the formulas above give $\ell_i(bv)=k_F\,\ell_i(v)$ for $i=1,\dots,4$, because $k_F$, $h_I$ and $k_E$ fix $F_1$, $I_1$ and $E_1$, respectively, and $\xi\circ h_0\in\C^\times\xi$:
    \[
    \begin{aligned}
    (bv)_2^{-1}(I_1)&=k_Fv_2^{-1}h_I^{-1}(I_1)=k_F\,\ell_2(v),\\
    (bv)_2^{-1}(bv)_1(E_1)&=k_Fv_2^{-1}v_1(k_E^{-1}E_1)=k_F\,\ell_3(v),\\
    \ker(\xi\circ(bv)_3)&=\ker(\xi\circ h_0v_3k_F^{-1})=k_F\,\ell_4(v).
    \end{aligned}
    \]
    Hence the cross-ratio of $\ell_1(v),\dots,\ell_4(v)$ is a nonconstant $B_L$-invariant rational function on $Y$. 
    \item If $K = \Sp_4$, then $L_E = \GL(E)$, and $L \times \Gm$ acts on the dimension 8 quotient $\mathrm{Hom}(E,I) \oplus \mathrm{Hom}(F,I)$ of $Y$ through $\mathrm{GL}(E) \times \mathrm{GL}(I)$, whose Borel subgroup has dimension 6. In particular, $B_L$ has no open orbit on this quotient, and thus it also cannot have one on $Y$.
\end{itemize}
With this, we have disqualified all the candidates in \eqref{eq:symplectic-families}.

\subsubsection{Type (2) and Type (3).}\label{subsubsection positive}
 For $\SL_2\times\SO_m$ with $m \geq 3$ we argue as in Theorem \ref{thm:freudenthal}, now for the reducible Jordan algebra $J_m$. Let $f_1,f_2$ be a basis of $\C^2$ with $f_1$ an eigenvector of $B_{\SL_2}$. Let $\ell \subset \C^m$ be an isotropic line, and set $P = B_{\SL_2} \times P_\ell$ where $P_\ell \subset \SO_m$ is the stabilizer of $\ell$. Consider
 $$W = (f_1 \otimes \ell^\perp) \oplus (f_2 \otimes \ell)$$
 which is $V_{\lambda > 0}$ for the cocharacter $\lambda$ acting with weights $1,-1$ on $f_1,f_2$ and with weights $2,0,-2$ on $\ell, \ell^\perp/\ell, \C^m/\ell^\perp$. Thus, $W \subset \N(V)$, and $W$ is $P$-stable. 

 The invariants of $G'$ are generated by the discriminant $q$ of the binary quadratic form $(s,t)\mapsto Q_m(sw_1+tw_2)$, where $w=f_1\otimes w_1+f_2\otimes w_2$. It is irreducible, since $G'$ has no nonconstant invariants of smaller degree, so $\N(V)=\{q=0\}$ is an irreducible hypersurface of dimension $2m-1$. The points $w\in\N(V)$ for which $w_1,w_2$ span a plane on which $Q_m$ has rank one form a single $G$-orbit by Witt's theorem; it has dimension $2m-1$ (the planes form a family of dimension $2m-5$, and $\GL_2$ acts simply transitively on their bases), so it is open in $\N(V)$. As $W$ contains such points, for instance $f_1\otimes u+f_2\otimes e$ with $0\neq e\in\ell$ and $u\in\ell^\perp$ anisotropic, and as $G\cdot W$ is closed, we have $G\cdot W=\N(V)$. Since moreover $\dim G + \dim W - \dim(P \times \Gm) = (m-1)+m=\dim \N(V)$, the map $G \times^{P \times \Gm} W \to \N(V)$ is generically finite, and by Lemmas \ref{lem:finite} and \ref{lem:induction} it suffices to show that $W$ is spherical for the Levi factor of $P \times \Gm$, which is 
 $$L = T_{\SL_2} \times \GL(\ell) \times \SO(\ell^\perp/\ell) \times \Gm.$$
 As a representation of $L$, we have explicitly
 $$W = (f_1 \otimes \ell^\perp/\ell) \oplus (f_1 \otimes \ell) \oplus (f_2 \otimes \ell).$$
 The first summand is spherical for $\SO(\ell^\perp/\ell) \times \Gm$. Write $(a,b,c)$ for the coordinates of $T_{\SL_2} \times \GL(\ell) \times \Gm$, with $a$ acting on $f_1,f_2$ by $a^{\pm1}$, $b$ acting on $\ell$, and $c$ the scaling. The subtorus $\{ac=1\}$ acts trivially on the first summand, and on the two remaining lines $f_1\otimes\ell$ and $f_2\otimes\ell$ by the characters $b$ and $a^{-2}b$, which are linearly independent. Applying Lemma \ref{lem:extraline} twice (the second time with the subtorus $\{ac=1,\ b=1\}$, which also fixes $f_1\otimes\ell$ and acts on $f_2\otimes\ell$ by $a^{-2}$), we see that $W$ is $L$-spherical.

Finally, we consider the representation $(\SL_2\times\Spin_7,\C^2\otimes\C^8)$, arguing again along the lines of Theorem~\ref{thm:freudenthal}. Let $W=(f_1\otimes\ell^\perp)\oplus(f_2\otimes\ell)$ be the subspace above for $m=8$, where we now take the isotropic line $\ell\subset\C^8$ to be stable under a Borel subgroup of $\Spin_7$; it is stable under $B_{\SL_2}\times P_\ell$, where $P_\ell\subset\SO_8$ is the stabilizer of $\ell$. Since $\Spin_7$ acts transitively on isotropic lines in $\C^8$, we get $(\SL_2\times\Spin_7)\cdot W=(\SL_2\times\SO_8)\cdot W=\N(V)$ as in \S\ref{sec:spin11}, and $1+6+\dim W=15=\dim\N(V)$, so the corresponding map is generically finite. The group $\Spin_7\cap P_\ell$ is a parabolic subgroup whose Levi factor $M_3$ is a double cover of $\GL_3=\GL(E)$, for a maximal isotropic subspace $E\subset\C^7$. Since the weights of $\C^8$ are $(\pm\frac12,\pm\frac12,\pm\frac12)$, $M_3$ acts on $\ell$ by $\det^{1/2}$ and on $\ell^\perp/\ell$ by $(E\otimes\det^{-1/2})\oplus(E^*\otimes\det^{1/2})$. Thus, as a representation of the Levi factor $T_{\SL_2}\times M_3\times\Gm$,
$$W=f_1\otimes\big((E\otimes{\det}^{-1/2})\oplus(E^*\otimes{\det}^{1/2})\big)\ \oplus\ (f_1\otimes\ell)\ \oplus\ (f_2\otimes\ell).$$
Choose a basis $e_1,e_2,e_3$ of $E$ whose flag is stable under a Borel subgroup $B_3$ of $M_3$, with dual basis $e_1^*,e_2^*,e_3^*$, and let $w_0=f_1\otimes(e_3+e_1^*+e_3^*)$. An element $(\tau,A,\sigma)$ of the Lie algebra of $T_{\SL_2}\times B_3\times\Gm$, with $A$ upper triangular and $\delta=\frac12\operatorname{tr}A$, acts on the four summands of $W$ by $$v\mapsto(\tau+\sigma-\delta)v+Av, \quad \xi\mapsto(\tau+\sigma+\delta)\xi-\xi\circ A$$ 
and by the scalars 
$$\tau+\sigma+\delta \,  \text{ and } -\tau+\sigma+\delta.$$ 
Calculating directly the action of $X = (\tau,A,\sigma)$ on $w_0$, we have
\begin{align*}
    X \cdot w_0 = f_1 \otimes \big[&a_{13} e_1 + a_{23}e_2 + (\tau+\sigma-\delta+a_{33})e_3\\ & +(\tau+\sigma+\delta-a_{11})e_1^* - a_{12}e_2^* + (\tau+\sigma+\delta-a_{13}-a_{33})e_3^*\big],
\end{align*}
so $(\tau,A,\sigma)$ fixes $w_0$ if and only if $a_{12}=a_{13}=a_{23}=0$ and $a_{33}=\delta-\tau-\sigma$, $a_{11}=a_{33}=\delta+\tau+\sigma$, that is, $\sigma=-\tau$ and $A=\operatorname{diag}(a,0,a)$. This stabilizer is two-dimensional, so the orbit of $w_0$ is open in the first summand, which has dimension $6=8-2$; and its identity component is a torus, on which the two lines are acted on with differentials $a$ and $a-2\tau$. These are linearly independent, so two applications of Lemma \ref{lem:extraline} show that $W$ is spherical for $T_{\SL_2}\times M_3\times\Gm$, and hence $\N(V)$ is spherical.

\appendix
\section{Integral representations of nonlinear $L$-functions}\label{appendix}
 
Let $(G',V)$ have spherical nilcone, let $d_1,\dots,d_r$ be the degrees of the basic invariants, and regard $G=G'\cdot\Gm$ as the Langlands dual group of an automorphic group $\check{G} \sim \check{G}' \times \Gm$, on the latter of which we consider a cuspidal automorphic representation $\pi \otimes \chi$. Writing $\varphi_\pi$ for the $G'$-valued $L$-parameter of $\pi$ and supposing that it fixes only the cone point of $\N(V)$, the spectral period  of $\N(V)$ is, up to normalization,
\[
L_{\N(V)}(\varphi_\pi \times \chi) := \frac{L(\tfrac12,\pi,V)}{\prod_{i=1}^rL(\tfrac{d_i}2,\chi^{d_i})},
\]
(see \cite[\S3.2.4]{CV24}). Rankin--Selberg integrals representing such ratios are therefore candidates for the automorphic periods Langlands dual to $\N(V)$, in the sense of \cite{CV24}. Table~\ref{tab:integrals} lists, for each $(G',V)$ of Theorems~\ref{thm:main} and \ref{thm:B} that is not multiplicity-free, the integral representations of $L(s,\pi,V)$ known to us. 
\begin{table}[ht]
\centering
\footnotesize
\setlength{\tabcolsep}{3pt}
\renewcommand{\arraystretch}{1.2}
\begin{tabular}{>{\raggedright\arraybackslash}p{3.5cm}c>{\raggedright\arraybackslash}p{2.1cm}>{\raggedright\arraybackslash}p{3.0cm}}
\hline
$(G',V)$ & $d_i$ & automorphic group & integral for $L(s,\pi,V)$  \\
\hline
$(\SL_2,S^3\C^2)$ & $4$ & $\GL_2$ & \cite{BGH96}  \\
$(\SL_2,S^4\C^2)$ & $2,3$ & $\GL_2$ &  \cite{Gin95a} \\
$(\SL_3,\mathfrak{sl}_3)$ & $2,3$ & $\GL_3$ & \cite{Gin91}; dualized in \cite{CV24} \\
$(\Sp_6,\wedge^2_0\C^6)$ & $2,3$ & $\mathrm{GSpin}_7$ &  \cite{GR94} \\
$(\Sp_6,\wedge^3_0\C^6)$ & $4$ & $\mathrm{GSpin}_7$ & --- \\
$(\SL_6,\wedge^3\C^6)$ & $4$ & $\GL_6$ & \cite{GR00} \\
$(\Spin_{11},\C^{32})$ & $4$ & $\mathrm{GSp}_{10}$ & --- \\
$(\Spin_{12},\C^{32})$ & $4$ & $\mathrm{GSO}_{12}$ &  \cite{Hun08} \\
$(F_4,\C^{26})$ & $2,3$ & $F_4$ & --- \\
$(E_7,\C^{56})$ & $4$ & $E_7$ & \cite{Gin95b} \\
$(\mathrm{SL}_2^{\times 3},\C^2\otimes\C^2\otimes\C^2)$ & $4$ & $\GL_2^3$ &  \cite{Gar87, PSR87}; dualized in \cite{CV24} \\
$(\SL_2\times\SO_m,\C^2\otimes\C^m)$, $m\ne4$ & $4$ & $\GL_2\times\SO_m^\vee$ & \cite{GRS98, Gin90} \\
$(\SL_2\times\Spin_7,\C^2\otimes\C^8)$ & $4$ & $\GL_2\times\mathrm{GSp}_6$ & --- \\
\hline
\end{tabular}
\vspace{0.2cm}
\caption{Known integral representations of $L(s,\pi,V)$ for the representations with spherical, non-multiplicity-free nilcone. A dash means that we know of no integral representation. The column ``automorphic group'' indicates an automorphic group whose dual group contains $G'$ acting on $V$.}\label{tab:integrals}
\end{table}
 
Among multiplicity-free representations, the nilcone is the entire vector space or a hypersurface. For instance, $(\Sp_4,\wedge^2_0\C^4) \simeq (\mathrm{SO}_5, \C^5)$, whose nilcone is the affine cone over the Lagrangian Grassmannian $\mathrm{LGr}(2,4)$, underlies the Bump--Friedberg--Ginzburg integral. Its relative Langlands dual was studied in \cite{CCGT}.

\end{document}